\documentclass[12pt]{amsart}
\usepackage{bbm}  

\usepackage[numbers,sort&compress]{natbib}  

\usepackage[top=1in, bottom=1in, left=1in, right=1in]{geometry}
\usepackage{times}

\usepackage{amssymb,amsmath,amsthm}
\usepackage{mathrsfs} 
\usepackage{enumitem}
\usepackage[hyphens]{url}
\usepackage{dsfont}
\usepackage{graphicx,tikz}

\usepackage[colorlinks=true, linkcolor=blue, citecolor=blue, urlcolor=purple]{hyperref}   

\usepackage{graphicx}
\usepackage{color}

\numberwithin{equation}{section}

\theoremstyle{plain}
\newtheorem{thm}{Theorem}
\newtheorem{lem}{Lemma}

\newtheorem{cor}{Corollary}

\theoremstyle{remark}
\newtheorem{remark}{Remark}

\theoremstyle{definition}

\theoremstyle{remark}

\newcommand{\bs}\boldsymbol{}

\renewcommand{\hat}{\widehat}

\renewcommand{\phi}{\varphi}

\definecolor{red}{rgb}{1,0,0}
\definecolor{orange}{rgb}{0.7,0.3,0}
\definecolor{blue}{rgb}{.2,.6,.75}
\definecolor{green}{rgb}{.4,.7,.4}

\begin{document}
\title[On Montgomery-type estimates for large values of the Riemann zeta function]
        {On Montgomery-type estimates for large values of the Riemann zeta function}

\author{Qiyu Yang}
\author{Shengbo Zhao$^{2,\dag}$}

\thanks
{
$\dag$ Corresponding author.\\
$^{1}$ School of Mathematics and Statistics, Henan Normal University, Xinxiang, 453007, People's Republic of China, E-mail address: qyyang.must@gmail.com.\\
$^{2}$ School of Mathematical Sciences,
Key Laboratory of Intelligent Computing and Applications(Ministry of Education),
Tongji University, Shanghai 200092, China, E-mail address: shengbozhao@hotmail.com.
}


\date{\today}

\begin{abstract}
Motivated by the work of Montgomery and Daodao Yang, we investigate Montgomery-type estimates for large values of the Riemann zeta function. This can be seen as an extension of our previous work.
\end{abstract}

\maketitle

\section{Introduction} \label{sec:intr}
The Riemann zeta function plays a crucial role in analytic number theory. Estimates for its large values are closely related to the distribution of its non-trivial zeros. Therefore, studying the oscillatory behavior of $\zeta(s)$ within the critical strip will deepen our understanding of the distribution of prime numbers. For $\sigma>1$, the analytic behavior of $|\zeta(\sigma+it)|$ is well understood, as the zeta function is defined by an absolutely convergent Dirichlet series in this region. In the range $1/2\leq \sigma\leq 1$, there remains a considerable gap between the $O$-results and the $\Omega$-results of $|\zeta(\sigma+it)|$.

Under RH, for any fixed $1/2<\sigma<1$, we have \cite{Titchmarsh}
\begin{equation}\label{Titchmarsh-upper-bound}
\begin{aligned}
\log\zeta(\sigma+it)\ll\frac{(\log t)^{2-2\sigma}}{\log\log t},
\end{aligned}
\end{equation}
as $t\rightarrow\infty$.

In 1977, Montgomery \cite{Montgomery1977} proved that, for fixed $1/2<\sigma<1$ and for any real $\theta$,
\begin{equation}\label{Montgomery-bound}
\begin{aligned}
\underset{T^{(\sigma-1/2)/3}\leq t\leq T}{\max}\Re\big(e^{-i\theta}\log\zeta(\sigma+it)\big)
\geq\frac{1}{20}(\sigma-1/2)^{1/2}\frac{(\log T)^{1-\sigma}}{(\log\log T)^{\sigma}}
\end{aligned}
\end{equation}
holds for all sufficiently large $T$. Moreover, Lamzouri \cite{Lamzouri2011} conjectured that the true order of magnitude of $\max_{T\leq t\leq 2T}\log |\zeta(\sigma+it)|$ should match the $\Omega$-result \eqref{Montgomery-bound} instead of the $O$-result \eqref{Titchmarsh-upper-bound}.

Using the resonance method, Aistleitner \cite{Aist2016} improved the lower bound of \eqref{Montgomery-bound} by proving that
\begin{equation}\label{Aistleitner-bound}
\begin{aligned}
\underset{0\leq t\leq T}{\max}|\zeta(\sigma+it)|\geq \exp\bigg(0.18(2\sigma-1)^{1-\sigma}\frac{(\log T)^{1-\sigma}}{(\log\log T)^{\sigma}}\bigg)
\end{aligned}
\end{equation}
in the case $\theta\equiv0\pmod {2\pi}$. Recently, the author \cite{Yang2024} employed the resonance method to further improve the result \eqref{Aistleitner-bound}. For $1/2<\sigma<0.88$, Jaskari \cite{Jaskari2024} provided new insight into the behavior of $\Re\big(e^{-i\theta}\log\zeta(\sigma+it)\big)$ when $t$ lies in $[T^{\beta},T]$, for each $\beta\in(0,1)$ and real $\theta$.

Over the past decade, the resonance method developed by Soundararajan \cite{Sound2008} is now widely regarded as a powerful tool for obtaining large values of the Riemann zeta function. For a more detailed introduction and further developments of this method, see
\cite{Aist2016,Aist2019,Bondarenko2023,Bondarenko2017,Bondarenko2018,Darbar2025,de la2019,Dong2022,Dong2023,Sounda2021,Yangdaodao2022,Yangdaodao2023,Yangdaodao2024,Yang2024}.

In this paper, building upon the framework of the author's previous work \cite{Yang2024} and some results of Daodao Yang in \cite{Yangdaodao2023}, we obtain the following Montgomery-type results for the Riemann zeta function.

\section{Statement of results}
\begin{thm}\label{main-thm1}
Let $\eta\in(0,1)$, $\sigma\in(1/2,1)$ be fixed. For all sufficiently large $T$, we have
\begin{equation}
\begin{aligned}
\underset{T^{\eta}\leq |t|\leq T}{\max}\Re\big(e^{-i\theta}\log\zeta(\sigma+it)\big)
\geq A_{\sigma,\theta,\eta}\frac{(\log T)^{1-\sigma}}{(\log\log T)^{\sigma}},
\end{aligned}
\end{equation}
for any $\theta\in[0,\frac{\pi}{2})\cup(\frac{3\pi}{2},2\pi]$. Here $A_{\sigma,\theta,\eta}$ is a positive number depending on $\sigma$, $\theta$, and $\eta$, and satisfies
\[
A_{\sigma,\theta,\eta}<\cos\theta
\left(\frac{\sigma}{1-\sigma}+o_{\sigma}(1)\right)
\left(\frac{1}{\sigma\big(1+\nu(\sigma)\big)}\min\big(1-\eta,1-\mu(\sigma-\epsilon)\big)\right)^{1-\sigma},
\]
where $\nu(\sigma)$ and $\mu(\sigma-\epsilon)$ are given by
\[
\nu(\sigma):=\int_0^1\frac{t^{\sigma}}{2-t^{\sigma}}\,dt \,\,\,\text{and}\,\,\,\mu(\sigma-\epsilon):=\min\Big(\frac{3(1-\sigma+\epsilon)}{2-\sigma+\epsilon},
\max\Big(\frac{3(1-\sigma+\epsilon)}{7\sigma-4-7\epsilon},\frac{9(1-\sigma+\epsilon)}{8\sigma-2-8\epsilon}\Big)\Big),
\]
respectively.
\end{thm}
\begin{remark}
It is worth noting that the lower bound constant in \eqref{Montgomery-bound} is independent of $\theta$, whereas in our case the lower bound constant depends on the choice of the parameter $\theta$. Here, the parameter $\theta$ is restricted to this range to ensure that $\cos\theta>0$ throughout the proof.

By taking $\eta=\frac{\sigma-1/2}{3}$, we have
\begin{equation}
\begin{aligned}
\underset{T^{(\sigma-1/2)/3}\leq |t|\leq T}{\max}\Re\big(e^{-i\theta}\log\zeta(\sigma+it)\big)
\geq (A_{\sigma,\theta}'-\epsilon)\frac{(\log T)^{1-\sigma}}{(\log\log T)^{\sigma}},
\end{aligned}
\end{equation}
where
\begin{equation*}
\begin{aligned}
A'_{\sigma,\theta}&=\cos\theta
\left(\frac{\sigma}{1-\sigma}+o_{\sigma}(1)\right)
\left(\frac{1}{\sigma\big(1+\nu(\sigma)\big)}\min\big(1-(\sigma-1/2)/3,1-\mu(\sigma-\epsilon)\big)\right)^{1-\sigma}\\
&>\frac{1}{20}\Big(\sigma-\frac12\Big)^{\frac12}.
\end{aligned}
\end{equation*}
for any $\theta\in[0,1.53)\cup (4.75,2\pi]$. Therefore, within this range for $\theta$, we can significantly improve Montgomery's classical result \eqref{Montgomery-bound}.
\end{remark}

By taking $\theta=0$, $2\pi$ in the above, we derive the following.

\begin{cor}\label{main-cor1}
Let $\eta\in(0,1)$, $\sigma\in(1/2,1)$ be fixed. For all sufficiently large $T$, we have
\begin{equation}
\begin{aligned}
\underset{T^{\eta}\leq |t|\leq T}{\max}|\zeta(\sigma+it)|
\geq \exp\Big(B_{\sigma,\eta}\frac{(\log T)^{1-\sigma}}{(\log\log T)^{\sigma}}\Big).
\end{aligned}
\end{equation}
Here $B_{\sigma,\eta}$ is a positive number depending on $\sigma$, and $\eta$, and satisfies
\[
B_{\sigma,\eta}<
\left(\frac{\sigma}{1-\sigma}+o_{\sigma}(1)\right)
\left(\frac{1}{\sigma\big(1+\nu(\sigma)\big)}\min\big(1-\eta,1-\mu(\sigma-\epsilon)\big)\right)^{1-\sigma}.
\]
\end{cor}

\begin{remark}
By employing a sharper zero-density estimate for $\zeta(s)$ (see Lemma \ref{zero-density estimate}) together with more delicate analysis in the proof, we improved the constant obtained in the author's previous work \cite{Yang2024}.
\end{remark}

\begin{thm}\label{main-thm2}
Let $\eta\in(0,1)$, $\sigma\in(1/2,1)$ be fixed. Assuming RH, for all sufficiently large $T$, we have
\begin{equation}
\begin{aligned}
\underset{T^{\eta}\leq |t|\leq T}{\max}\Re\big(e^{-i\theta}\log\zeta(\sigma+it)\big)
\geq C_{\sigma,\theta,\eta}\frac{(\log T)^{1-\sigma}}{(\log\log T)^{\sigma}},
\end{aligned}
\end{equation}
for any $\theta\in[0,\frac{\pi}{2})\cup(\frac{3\pi}{2},2\pi]$. Here $C_{\sigma,\theta,\eta}$ is a positive number depending on $\sigma$, $\theta$, and $\eta$, and satisfies
\[
C_{\sigma,\theta,\eta}<\cos\theta
\bigg(\frac{\sigma}{1-\sigma}+o_{\sigma}(1)\bigg)
\bigg(\frac{1-\eta}{\sigma\big(1+\nu(\sigma)\big)}\bigg)^{1-\sigma}.
\]
\end{thm}

Setting $\theta=0$, $2\pi$ in the above yields the following result.

\begin{cor}\label{main-cor2}
Let $\eta\in(0,1)$, $\sigma\in(1/2,1)$ be fixed. Assuming RH, for all sufficiently large $T$, we have
\begin{equation}
\begin{aligned}
\underset{T^{\eta}\leq |t|\leq T}{\max}|\zeta(\sigma+it)|
\geq \exp\Big(D_{\sigma,\eta}\frac{(\log T)^{1-\sigma}}{(\log\log T)^{\sigma}}\Big).
\end{aligned}
\end{equation}
Here $D_{\sigma,\eta}$ is a positive number depending on $\sigma$, and $\eta$, and satisfies
\[
D_{\sigma,\eta}<
\bigg(\frac{\sigma}{1-\sigma}+o_{\sigma}(1)\bigg)
\bigg(\frac{1-\eta}{\sigma\big(1+\nu(\sigma)\big)}\bigg)^{1-\sigma}.
\]
\end{cor}



\section{Preliminaries}\label{Preliminaries}

\begin{lem}\label{zero-density estimate}
Let $1/2\leq\sigma\leq1$. We have
\begin{equation*}
\begin{aligned}
N(\sigma,T)\ll T^{A(\sigma)(1-\sigma)+o_T(1)},
\end{aligned}
\end{equation*}
where
\begingroup
\renewcommand{\arraystretch}{4}
\begin{equation}
\begin{aligned}
A(\sigma) \leq
\begin{cases}
\frac{3}{2-\sigma}, & \frac{1}{2} \leq \sigma \leq \frac{3}{4}; \\
\frac{3}{7\sigma-4}, & \frac{3}{4} \leq \sigma \leq \frac{10}{13}; \\
\frac{9}{8\sigma-2}, & \frac{10}{13} \leq \sigma \leq 1.
\end{cases}
\end{aligned}
\end{equation}
\endgroup
\end{lem}
\begin{proof}
See \cite[pages 273, 290]{Ivic1985}.
\end{proof}
\begin{remark}
In fact, we can write $A(\sigma)(1-\sigma):=\mu(\sigma)$ as the following form
\[
\mu(\sigma)=\min\Big(\frac{3(1-\sigma)}{2-\sigma},
\max\Big(\frac{3(1-\sigma)}{7\sigma-4},\frac{9(1-\sigma)}{8\sigma-2}\Big)\Big)
\quad\text{for}\quad 1/2\leq\sigma\leq1.
\]
\end{remark}

\subsection{Truncating $\log\zeta(\sigma+it)$ by a Dirichlet polynomial}

In what follows, we shall list some lemmas for our proof. For the proof of Theorem \ref{main-thm1}, we first state the following formula for $e^{-i\theta}\log\zeta(\sigma+it)$.

\begin{lem}\label{truncated-log-zeta}
Let $0<\eta<1$ be given, and let $1/2<\sigma<1$ be fixed and $Y=(\log T)^{3/(\sigma-1/2)}$. We have
\begin{equation}\label{truncated-e-i-theta-log-zeta}
\begin{aligned}
e^{-i\theta}\log\zeta(\sigma+it)=e^{-i\theta}\sum_{p\leq Y}\frac{1}{p^{\sigma+it}}+O_{\sigma,Y}(1)
\end{aligned}
\end{equation}
for all $t\in [T^{\eta},T]$ except for a set $\delta(T)$ of measure $\ll  T^{\mu(\sigma-\epsilon)
+o_{\sigma}(1)}$,
where
\begin{equation}\label{measure-delta-T}
\begin{aligned}
\mu(\sigma-\epsilon)=\min\Big(\frac{3(1-\sigma+\epsilon)}{2-\sigma+\epsilon},
\max\Big(\frac{3(1-\sigma+\epsilon)}{7\sigma-4-7\epsilon},\frac{9(1-\sigma+\epsilon)}{8\sigma-2-8\epsilon}\Big)\Big).
\end{aligned}
\end{equation}
\end{lem}

\begin{proof}
By taking $\sigma_0=\sigma-\epsilon$, $\sigma_1=\sigma_0+\frac{1}{\log Y}$, and $Y=(\log T)^{\frac{3}{\sigma-1/2}}$ in \cite[Lemma 1]{Granville2006}, and using the zero-density result in Lemma \ref{zero-density estimate}, we obtain this lemma by an argument similar to that in \cite[Lemma 1]{Yang2024}.
\end{proof}

\subsection{Constructing the resonator}
Let $X=L(\log T)(\log\log T)$ with the parameter $L$ still to be chosen. As in \cite{Yang2024}, let $f(n)$ be a completely multiplicative function, and define $f(p)$ by
\begin{equation*}\label{def-r(p)}
\begin{aligned}
f(p):=1-\Big(\frac{p}{X}\Big)^{\sigma}
\end{aligned}
\end{equation*}
for $p\leq X$. We also define $f(1)=1$ and $f(p)=0$ for $p>X$. We define the Dirichlet polynomial $R(t)=\sum_{n=1}^{+\infty}f(n)n^{-it}$, designed to resonate with $\Re\big(e^{-i\theta}\log\zeta(\sigma+it)\big)$ and to produce its large values. In fact, we can write $R(t)$ in the following form
\begin{equation*}\label{product-form-R(n)}
\begin{aligned}
R(t)=\prod_{p\leq X}\big(1-f(p)p^{-it}\big)^{-1}.
\end{aligned}
\end{equation*}
By the Prime Number Theorem, we deduce that
\footnote{Here $o_{\sigma,T}(1)\rightarrow0$ as $T\rightarrow\infty$ for any fixed $\sigma\in(1/2,1)$.}
\begin{equation}\label{upper-bound-R(t)^2}
\begin{aligned}
|R(t)|^2\leq\exp\Big(2\sigma\big(1+o(1)\big)\frac{X}{\log X}\Big)\ll T^{2\sigma L+o_{\sigma,T}(1)}.
\end{aligned}
\end{equation}

Set $\Phi(t):=e^{-t^2}$. Also, we define
\begin{equation*}\label{def-M2}
\begin{aligned}
\mathscr{M}_2(\sigma,Y,R,T):=
\int_{|t|\in[T^{\eta},T]}\Re\Big(e^{-i\theta}\sum_{p\leq Y}\frac{1}{p^{\sigma+it}}\Big)|R(t)|^2\Phi\Big(\frac{\log T}{T}t\Big)\,dt,
\end{aligned}
\end{equation*}

\begin{equation*}\label{def-M1}
\begin{aligned}
\mathscr{M}_1(R,T):=
\int_{|t|\in[T^{\eta},T]}|R(t)|^2\Phi\Big(\frac{\log T}{T}t\Big)\,dt,
\end{aligned}
\end{equation*}

\begin{equation*}\label{def-A2}
\begin{aligned}
\mathscr{A}_2(\sigma,Y,R,T):=
\int_{-\infty}^{+\infty}\Re\Big(e^{-i\theta}\sum_{p\leq Y}\frac{1}{p^{\sigma+it}}\Big)|R(t)|^2\Phi\Big(\frac{\log T}{T}t\Big)\,dt,
\end{aligned}
\end{equation*}

\begin{equation*}\label{def-A1}
\begin{aligned}
\mathscr{A}_1(R,T):=
\int_{-\infty}^{+\infty}|R(t)|^2\Phi\Big(\frac{\log T}{T}t\Big)\,dt.
\end{aligned}
\end{equation*}
Thus,
\begin{equation*}\label{def-A1}
\begin{aligned}
\underset{T^{\eta}\leq |t|\leq T}{\max}\Re\Big(e^{-i\theta}\sum_{p\leq Y}\frac{1}{p^{\sigma+it}}\Big)
\geq\frac{|\mathscr{M}_2(\sigma,Y,R,T)|}{\mathscr{M}_1(R,T)}.
\end{aligned}
\end{equation*}

Regarding $\mathscr{M}_2(\sigma,Y,R,T)$ and $\mathscr{M}_1(R,T)$, we have the following lemma.

\begin{lem}\label{formula-M1-M2}
For $L<\frac{1-\eta}{\sigma(1+\nu(\sigma))}$, we have
\begin{equation}\label{formula-M1-A1}
\begin{aligned}
\mathscr{A}_1(R,T)=\mathscr{M}_1(R,T)+O(T^{2\sigma L+\eta+o_{\sigma,T}(1)})
\end{aligned}
\end{equation}
and
\begin{equation}\label{formula-M2-A2}
\begin{aligned}
\mathscr{A}_2(\sigma,Y,R,T)=\mathscr{M}_2(\sigma,Y,R,T)+O(T^{2\sigma L+\eta+o_{\sigma,T}(1)})
\end{aligned}
\end{equation}
for all sufficiently large $T$, where $\nu(\sigma)$ satisfies
\[
\nu(\sigma)=\int_0^1\frac{t^{\sigma}}{2-t^{\sigma}}\,dt.
\]
\end{lem}

\begin{proof}
We first give the proof of \eqref{formula-M1-A1}. Since $\hat{\Phi}(x)\geq0$, it follows that\footnote{Here $o_T(1)\rightarrow0$ as $T\rightarrow\infty$.}
\begin{equation}\label{lower-bound-A1}
\begin{aligned}
\mathscr{A}_1(R,T)&=\sum_{m,n=1}^{+\infty}f(m)f(n)\int_{-\infty}^{+\infty}\Big(\frac{m}{n}\Big)^{it}\Phi\Big(\frac{\log T}{T}t\Big)\,dt\\
&\geq \sum_{n=1}^{+\infty}f(n)^2\int_{-\infty}^{+\infty}\Phi\Big(\frac{\log T}{T}t\Big)\,dt\gg T^{1+L\sigma(1-\nu(\sigma))+o(1)},
\end{aligned}
\end{equation}
where
\[
\nu(\sigma):=\int_0^1\frac{t^{\sigma}}{2-t^{\sigma}}\,dt.
\]
In the final step of obtaining the lower bound in \eqref{lower-bound-A1}, it follows from Dong's argument (see \cite[page 79]{Dong2022}).

Write
\begin{equation}\label{proof-formula-M1-A1-2}
\begin{aligned}
\mathscr{A}_1(R,T)&=\bigg(\int_{|t|\in[T^{\eta},T]}+\int_{|t|\geq T}+\int_{|t|\leq T^{\eta}}\bigg)|R(t)|^2\Phi\Big(\frac{\log T}{T}t\Big)\,dt.
\end{aligned}
\end{equation}
By \eqref{upper-bound-R(t)^2}, we have
\begin{equation}\label{proof-formula-M1-A1-3}
\begin{aligned}
\int_{|t|\leq T^{\eta}}|R(t)|^2\Phi\Big(\frac{\log T}{T}t\Big)\,dt
\ll T^{2\sigma L+\eta+o_{\sigma,T}(1)}.
\end{aligned}
\end{equation}
Also we note that
\begin{equation}\label{proof-formula-M1-A1-4}
\begin{aligned}
\int_{|t|\geq T}|R(t)|^2\Phi\Big(\frac{\log T}{T}t\Big)\,dt
\ll \frac{T^{2\sigma L+1}}{\log T}\int_{\log T}^{+\infty}e^{-u}\,du\ll T^{2\sigma L+o_{\sigma,T}(1)}.
\end{aligned}
\end{equation}
Set $2\sigma L+\eta<1+L\sigma(1-\nu(\sigma))$. Combining \eqref{lower-bound-A1}-\eqref{proof-formula-M1-A1-4}, we obtain
\[
\mathscr{A}_1(R,T)=\mathscr{M}_1(R,T)+O(T^{2\sigma L+\eta+o_{\sigma,T}(1)}).
\]
Next, we shall give the proof of $\eqref{formula-M2-A2}$.

For $\mathscr{A}_2(\sigma,Y,R,T)$, we deduce that
\begin{equation*}\label{A2-lower-bound}
\begin{aligned}
\mathscr{A}_2(\sigma,Y,R,T)&=\Re\bigg(\int_{-\infty}^{+\infty}\bigg(e^{-i\theta}\sum_{p\leq Y}\frac{1}{p^{\sigma+it}}\bigg)|R(t)|^2\Phi\Big(\frac{\log T}{T}t\Big)\,dt\bigg)\\
&=\Re\bigg(e^{-i\theta}\sum_{p\leq Y}\frac{1}{p^{\sigma}}
\sum_{m=1}^{+\infty}\sum_{n=1}^{+\infty}\int_{-\infty}^{+\infty}f(m)f(n)\Big(\frac{m}{pn}\Big)^{it}
\Phi\Big(\frac{\log T}{T}t\Big)\,dt\bigg)\\
&\geq\cos\theta\sum_{p\leq X}\frac{f(p)}{p^{\sigma}}
\sum_{k=1}^{+\infty}\sum_{n=1}^{+\infty}\int_{-\infty}^{+\infty}f(k)f(n)\Big(\frac{k}{n}\Big)^{it}
\Phi\Big(\frac{\log T}{T}t\Big)\,dt.
\end{aligned}
\end{equation*}
In the above inequality, the condition $\cos \theta>0$ for $\theta\in[0,\frac{\pi}{2})\cup(\frac{3\pi}{2},2\pi]$ is used.

Also we note that
\begin{equation*}\label{expansion-A1}
\begin{aligned}
\mathscr{A}_1(R,T):=
\int_{-\infty}^{+\infty}|R(t)|^2\Phi\Big(\frac{\log T}{T}t\Big)\,dt
=\sum_{k=1}^{+\infty}\sum_{n=1}^{+\infty}\int_{-\infty}^{+\infty}f(k)f(n)\Big(\frac{k}{n}\Big)^{it}
\Phi\Big(\frac{\log T}{T}t\Big)\,dt.
\end{aligned}
\end{equation*}

From the above two formulae, it follows that
\begin{equation}\label{ratio-formula-A2-A1}
\begin{aligned}
\frac{\mathscr{A}_2(\sigma,Y,R,T)}{\mathscr{A}_1(R,T)}
&\geq\cos\theta\sum_{p\leq X}\frac{f(p)}{p^{\sigma}}=\cos\theta\Big(\frac{\sigma}{1-\sigma}+o_{\sigma}(1)\Big)\frac{X^{1-\sigma}}{\log X},
\end{aligned}
\end{equation}
where
\[
X=L(\log T)(\log\log T).
\]

By \eqref{lower-bound-A1} and \eqref{ratio-formula-A2-A1}, we have
\begin{equation}\label{lower-bound-A2}
\begin{aligned}
\mathscr{A}_2(\sigma,Y,R,T)\gg T^{1+L\sigma(1-\nu(\sigma))+o(1)}.
\end{aligned}
\end{equation}

Also, we write
\begin{equation}\label{proof-formula-M2-A2}
\begin{aligned}
\mathscr{A}_2(\sigma,Y,R,T)&=\bigg(\int_{|t|\in[T^{\eta},T]}+\int_{|t|\geq T}+\int_{|t|\leq T^{\eta}}\bigg)\Re\bigg(e^{-i\theta}\sum_{p\leq Y}\frac{1}{p^{\sigma+it}}\bigg)
|R(t)|^2\Phi\Big(\frac{\log T}{T}t\Big)\,dt.
\end{aligned}
\end{equation}
Noting that $Y$ is a power of $\log T$, we obtain
\begin{equation*}\label{upper-bound-log-zeta(sigma+it)}
\begin{aligned}
\bigg|\Re\bigg(e^{-i\theta}\sum_{p\leq Y}\frac{1}{p^{\sigma+it}}\bigg)\bigg|\leq\sum_{p\leq Y}\frac{1}{p^{\sigma}}
\ll_{\sigma}\frac{Y^{1-\sigma}}{\log Y}\ll T^{o_{\sigma,T}(1)}.
\end{aligned}
\end{equation*}
Using the above upper bound, we can derive
\begin{equation}\label{proof-formula-M2-A2-1}
\begin{aligned}
\int_{|t|\leq T^{\eta}}\Re\bigg(e^{-i\theta}\sum_{p\leq Y}\frac{1}{p^{\sigma+it}}\bigg)
|R(t)|^2\Phi\Big(\frac{\log T}{T}t\Big)\,dt
\ll T^{2\sigma L+\eta+o_{\sigma,T}(1)},
\end{aligned}
\end{equation}
and
\begin{equation}\label{proof-formula-M2-A2-2}
\begin{aligned}
\int_{|t|\geq T}\Re\bigg(e^{-i\theta}\sum_{p\leq Y}\frac{1}{p^{\sigma+it}}\bigg)
|R(t)|^2\Phi\Big(\frac{\log T}{T}t\Big)\,dt
&\ll \frac{T^{2\sigma L+1+o_{\sigma,T}(1)}}{\log T}\int_{\log T}^{+\infty}e^{-u}\,du\\
&\ll T^{2\sigma L+o_{\sigma,T}(1)}.
\end{aligned}
\end{equation}
Let $2\sigma L+\eta<1+L\sigma(1-\nu(\sigma))$. Combining \eqref{lower-bound-A2}-\eqref{proof-formula-M2-A2-2}, we arrive at
\begin{equation*}
   \begin{aligned}
    \mathscr{A}_2(\sigma,Y,R,T)=\mathscr{M}_2(\sigma,Y,R,T)+O(T^{2\sigma L+\eta+o_{\sigma,T}(1)}).
    \end{aligned}
\end{equation*}
This completes the proof.
\end{proof}

\section{Proof of Theorem \ref{main-thm1}}\label{Proof-main-thm1}

Finally, combining Lemma \ref{formula-M1-M2} and \eqref{ratio-formula-A2-A1}, we obtain
\begin{equation}\label{ratio-M2-M1}
\begin{aligned}
\frac{\mathscr{M}_2(\sigma,Y,R,T)}{\mathscr{M}_1(R,T)}
&=\frac{\mathscr{A}_2(\sigma,Y,R,T)+O(T^{2\sigma L+\eta+o_{\sigma,T}(1)})}{\mathscr{A}_1(R,T)+O(T^{2\sigma L+\eta+o_{\sigma,T}(1)})}\\
&=\cos\theta\Big(\frac{\sigma}{1-\sigma}+o_{\sigma}(1)\Big)L^{1-\sigma}\frac{(\log T)^{1-\sigma}}{(\log\log T)^{\sigma}},
\end{aligned}
\end{equation}
where
\begin{equation}\label{L-condition-1}
\begin{aligned}
L<\frac{1-\eta}{\sigma(1+\nu(\sigma))}.
\end{aligned}
\end{equation}

Next, we write $\mathscr{M}_2(\sigma,Y,R,T)$ and $\mathscr{M}_1(R,T)$ in the following forms:
\begin{equation}\label{Separation-def-M2}
\begin{aligned}
\mathscr{M}_2(\sigma,Y,R,T):=
\bigg(\int_{|t|\in[T^{\eta},T]\setminus\delta(T)}+\int_{|t|\in\delta(T)}\bigg)
\Re\bigg(e^{-i\theta}\sum_{p\leq Y}\frac{1}{p^{\sigma+it}}\bigg)|R(t)|^2\Phi\Big(\frac{\log T}{T}t\Big)\,dt,
\end{aligned}
\end{equation}
and
\begin{equation}\label{Separation-def-M1}
\begin{aligned}
\mathscr{M}_1(R,T):=
\Big(\int_{|t|\in[T^{\eta},T]\setminus\delta(T)}+\int_{|t|\in\delta(T)}\Big)
|R(t)|^2\Phi\Big(\frac{\log T}{T}t\Big)\,dt.
\end{aligned}
\end{equation}
From \eqref{upper-bound-R(t)^2}, and noting that meas$(\delta(T))\ll  T^{\mu(\sigma-\epsilon)+o_{\sigma}(1)}$, we obtain
\begin{equation}\label{error-def-M2}
\begin{aligned}
\int_{|t|\in\delta(T)}
\Re\bigg(e^{-i\theta}\sum_{p\leq Y}\frac{1}{p^{\sigma+it}}\bigg)|R(t)|^2\Phi\Big(\frac{\log T}{T}t\Big)\,dt\ll T^{2\sigma L+\mu(\sigma-\epsilon)+o_{\sigma,L}(1)},
\end{aligned}
\end{equation}
and
\begin{equation}\label{error-def-M1}
\begin{aligned}
\int_{|t|\in\delta(T)}
|R(t)|^2\Phi\Big(\frac{\log T}{T}t\Big)\,dt\ll T^{2\sigma L+\mu(\sigma-\epsilon)+o_{\sigma,L}(1)}.
\end{aligned}
\end{equation}
Let
\begin{equation}\label{L-condition-2}
\begin{aligned}
2\sigma L+\mu(\sigma-\epsilon)+o_{\sigma,L}(1)<1+L\sigma(1-\nu(\sigma)).
\end{aligned}
\end{equation}
Combining \eqref{truncated-e-i-theta-log-zeta}, and \eqref{ratio-M2-M1}-\eqref{L-condition-2}, we deduce that

\begin{equation*}\label{final-result-thm1}
\begin{aligned}
\underset{T^{\eta}\leq |t|\leq T}{\max}\Re\big(e^{-i\theta}\log\zeta(\sigma+it)\big)
&\geq\frac
{
\int_{|t|\in[T^{\eta},T]\setminus\delta(T)}
\Re\Big(e^{-i\theta}\sum_{p\leq Y}\frac{1}{p^{\sigma+it}}\Big)|R(t)|^2\Phi\Big(\frac{\log T}{T}t\Big)\,dt
}
{
\int_{|t|\in[T^{\eta},T]\setminus\delta(T)}
|R(t)|^2\Phi\Big(\frac{\log T}{T}t\Big)\,dt
}\\
&\geq A_{\sigma,\theta,\eta}\frac{(\log T)^{1-\sigma}}{(\log\log T)^{\sigma}}.
\end{aligned}
\end{equation*}
Here $A_{\sigma,\theta,\eta}$ is less than
\[
\cos\theta
\left(\frac{\sigma}{1-\sigma}+o_{\sigma}(1)\right)
\left(\frac{1}{\sigma\big(1+\nu(\sigma)\big)}\min\big(1-\eta,1-\mu(\sigma-\epsilon)\big)\right)^{1-\sigma},
\]
where
\[
\nu(\sigma)=\int_0^1\frac{t^{\sigma}}{2-t^{\sigma}}\,dt \,\,\,\text{and}\,\,\,\mu(\sigma-\epsilon)=\min\Big(\frac{3(1-\sigma+\epsilon)}{2-\sigma+\epsilon},
\max\Big(\frac{3(1-\sigma+\epsilon)}{7\sigma-4-7\epsilon},\frac{9(1-\sigma+\epsilon)}{8\sigma-2-8\epsilon}\Big)\Big).
\]
Thus, the proof of Theorem \ref{main-thm1} is now complete.

\section{Proof of Theorem \ref{main-thm2}}

Let $0<\eta<1$ be given, and let $1/2<\sigma<1$ be fixed and $Y=(\log T)^{3/(\sigma-1/2)}$. Assuming RH, we have
\begin{equation*}\label{truncated-log-zeta-1}
\begin{aligned}
e^{-i\theta}\log\zeta(\sigma+it)=e^{-i\theta}\sum_{p\leq Y}\frac{1}{p^{\sigma+it}}+O_{\sigma,Y}(1)
\end{aligned}
\end{equation*}
for all $t\in [T^{\eta},T]$. By using the above formula in place of Lemma \ref{truncated-log-zeta}, Theorem \ref{main-thm2} follows from a similar argument as in Sect. \ref{Proof-main-thm1}.

\section{Final comments}
In \cite{Yangdaodao2023}, Daodao Yang proved that
\begin{equation*}\label{final-result-thm1}
\begin{aligned}
\underset{T^{\eta}\leq |t|\leq T}{\max}-\Re\frac{\zeta'}{\zeta}(\sigma+it)
&\geq C(\sigma,\eta)(\log T)^{1-\sigma}(\log\log T)^{1-\sigma},
\end{aligned}
\end{equation*}
where $C(\sigma,\eta)$ is a positive number depending on $\sigma$ and $\eta$, and satisfies
\begin{equation}\label{Daodao-Yang-constant}
\begin{aligned}
C(\sigma,\eta)<
\left(\frac{\sigma}{1-\sigma}+o_{\sigma}(1)\right)
\left(\frac{1}{\sigma\big(1+\nu(\sigma)\big)}\min\bigg(1-\eta,1-\frac{3(1-\sigma+\epsilon)}{2-\sigma+\epsilon}\bigg)\right)^{1-\sigma}.
\end{aligned}
\end{equation}

According to Daodao Yang's work on \cite[(24) and (25)]{Yangdaodao2023}, we have
\begin{equation*}\label{final-result-thm1}
\begin{aligned}
-e^{-i\theta}\frac{\zeta'}{\zeta}(\sigma+it)=e^{-i\theta}\sum_{p\leq Y}\frac{\log p}{p^{\sigma+it}}+O_{\sigma,Y}(1)
\end{aligned}
\end{equation*}
for all $t\in [T^{\eta},T]$ except for a set $\mathcal{E}(T)$ of measure $\ll  T^{\mu(\sigma-\epsilon)
+o_{\sigma}(1)}$,
where
\begin{equation*}\label{measure-delta-T}
\begin{aligned}
\mu(\sigma-\epsilon)=\min\Big(\frac{3(1-\sigma+\epsilon)}{2-\sigma+\epsilon},
\max\Big(\frac{3(1-\sigma+\epsilon)}{7\sigma-4-7\epsilon},\frac{9(1-\sigma+\epsilon)}{8\sigma-2-8\epsilon}\Big)\Big).
\end{aligned}
\end{equation*}
Using a proof completely similar to Theorem \ref{main-thm1}, we have
\begin{equation*}\label{final-result-thm1}
\begin{aligned}
\underset{T^{\eta}\leq |t|\leq T}{\max}-\Re\bigg(e^{-i\theta}\frac{\zeta'}{\zeta}(\sigma+it)\bigg)
&\geq\frac
{
\int_{|t|\in[T^{\eta},T]\setminus\mathcal{E}(T)}
\Re\Big(e^{-i\theta}\sum_{p\leq Y}\frac{\log p}{p^{\sigma+it}}\Big)|R(t)|^2\Phi\Big(\frac{\log T}{T}t\Big)\,dt
}
{
\int_{|t|\in[T^{\eta},T]\setminus\mathcal{E}(T)}
|R(t)|^2\Phi\Big(\frac{\log T}{T}t\Big)\,dt
}\\
&\geq \cos\theta\sum_{p\leq X}\frac{\log p}{p^{\sigma}}f(p)
\geq E_{\sigma,\theta,\eta}(\log T)^{1-\sigma}(\log\log T)^{1-\sigma},
\end{aligned}
\end{equation*}
for any $\theta\in[0,\frac{\pi}{2})\cup(\frac{3\pi}{2},2\pi]$. Here $E_{\sigma,\theta,\eta}$ is a positive number depending on $\sigma$, $\theta$, and $\eta$, and satisfies
\[
E_{\sigma,\theta,\eta}<\cos\theta
\left(\frac{\sigma}{1-\sigma}+o_{\sigma}(1)\right)
\left(\frac{1}{\sigma\big(1+\nu(\sigma)\big)}\min\big(1-\eta,1-\mu(\sigma-\epsilon)\big)\right)^{1-\sigma},
\]
where $\nu(\sigma)$ and $\mu(\sigma-\epsilon)$ are given by
\[
\nu(\sigma)=\int_0^1\frac{t^{\sigma}}{2-t^{\sigma}}\,dt \,\,\,\text{and}\,\,\,\mu(\sigma-\epsilon)=\min\Big(\frac{3(1-\sigma+\epsilon)}{2-\sigma+\epsilon},
\max\Big(\frac{3(1-\sigma+\epsilon)}{7\sigma-4-7\epsilon},\frac{9(1-\sigma+\epsilon)}{8\sigma-2-8\epsilon}\Big)\Big),
\]
respectively.

In particular, letting $\theta=0$, $2\pi$ in the above, we have
\begin{equation*}\label{final-result-thm1}
\begin{aligned}
\underset{T^{\eta}\leq |t|\leq T}{\max}-\Re\frac{\zeta'}{\zeta}(\sigma+it)
&\geq F_{\sigma,\theta}(\log T)^{1-\sigma}(\log\log T)^{1-\sigma},
\end{aligned}
\end{equation*}
where $F_{\sigma,\eta}$ is a positive number depending on $\sigma$ and $\eta$, and satisfies
\begin{equation*}\label{Yang-constant-F}
\begin{aligned}
F_{\sigma,\eta}<
\left(\frac{\sigma}{1-\sigma}+o_{\sigma}(1)\right)
\left(\frac{1}{\sigma\big(1+\nu(\sigma)\big)}\min\big(1-\eta,1-\mu(\sigma-\epsilon)\big)\right)^{1-\sigma}.
\end{aligned}
\end{equation*}

Hence, by employing a sharper zero-density result (see Lemma \ref{zero-density estimate}) instead of Ingham's classical estimate \cite{Ingham1940}, we achieve a slight improvement in the constant appearing in Daodao Yang's earlier result in \eqref{Daodao-Yang-constant}.

\section*{Acknowledgments}
Qiyu Yang was supported by the National Natural Science Foundation of China
(Grant No. 12601011) and the Natural Science Foundation of Henan Province
(Grant No. 252300421782).

\bigskip


\begin{thebibliography}{100}



\bibitem{Aist2016}
C. Aistleitner, {\it Lower bounds for the maximum of the Riemann zeta function along vertical
lines}, Math. Ann. {\bf 365} (2016), 473-496.

\bibitem{Aist2019}
C. Aistleitner, K. Mahatab, and M. Munsch, {\it Extreme values of the Riemann zeta function on the $1$-line}, Int. Math. Res. Not. IMRN {\bf 2019}, 6924-6932.




\bibitem{Bondarenko2023}
A. Bondarenko, P. Darbar, M. V. Hagen, W. Heap, and K. Seip, {\it A dichotomy for extreme values of zeta and Dirichlet $L$-functions}, Bull. Lond. Math. Soc. {\bf55} (2023), 2963-2975.


\bibitem{Bondarenko2017}
A. Bondarenko and K. Seip, {\it Large greatest common divisor sums and extreme values of the
Riemann zeta function}, Duke Math. J. {\bf 166} (2017), 1685-1701.




\bibitem{Bondarenko2018}
A. Bondarenko and K. Seip, {\it Note on the resonance method for the Riemann zeta function},
Oper. Theory Adv. Appl. {\bf 261} (2018), 121-139.

\bibitem{Darbar2025}
P. Darbar and G. Maiti, {\it Large values of quadratic Dirichlet $L$-functions}, Math. Ann. {\bf392} (2025), 4573-4605.

\bibitem{de la2019}
R. de la Bret\`{e}che and G. Tenenbaum, {\it Sommes de G\'{a}l et applications}, Proc. Lond. Math. Soc. {\bf 119} (2019), 104-134.

\bibitem{Dong2022}
Z. Dong, {\it Distribution of values of the Riemann zeta function}, Universit Paris-Est Crteil Val-de-Marne Paris 12, posted on 2022, https://theses.hal.science/tel-04284187.

\bibitem{Dong2023}
Z. Dong and B. Wei, {\it A note on the large values of $|\zeta^{(\ell)}(1+it)|$}, Bull. Aust. Math. Soc. {\bf108} (2023), 217-223.





\bibitem{Granville2006}
A. Granville and K. Soundararajan, {\it Extreme values of $|\zeta(1+it)|$}, in: The Riemann
zeta function and related themes: papers in honour of Professor K. Ramachandra,
volume 2 of Ramanujan Math. Soc. Lect. Notes Ser., pages 65-80. Ramanujan Math.
Soc., Mysore, 2006.



\bibitem{Ingham1940}
A. E. Ingham, {\it On the estimation of $N(\sigma,T)$}, Q. J. Math. {\bf 11} (1940), 291-292.


\bibitem{Ivic1985}
A. Iv\'{i}c, {\it The theory of the Riemann zeta-function with applications}, John Wiley, New York, 1985.

\bibitem{Jaskari2024}
M. Jaskari, {\it Applying the resonance method to $\Re(e^{-i\theta}\log\zeta(\sigma+it))$}, Funct. Approx. Comment. Math. {\bf70} (2024), 263-275.

\bibitem{Lamzouri2011}
 Y. Lamzouri, {\it On the distribution of extreme values of zeta and $L$-functions in the strip $1/2 <\sigma < 1$}, Int. Math. Res. Not. IMRN {\bf 2011}, 5449-5503.


%



\bibitem{Montgomery1977}
H. L. Montgomery, {\it Extreme values of the Riemann zeta function}, Comment. Math. Helv. {\bf 52} (1977), 511-518.



\bibitem{Sound2008}
K. Soundararajan, {\it Extreme values of zeta and $L$-functions}, Math. Ann. {\bf 342} (2008), 467-486.


\bibitem{Sounda2021}
K. Soundararajan, {\it The distribution of values of zeta and $L$-functions}, Proc. Int. Cong.
Math. 2022, Vol. 2, pp. 1260-1310.



\bibitem{Titchmarsh}
 E. C. Titchmarsh, {\it The theory of the Riemann Zeta-Function.} Second edition, Edited and with a preface
by D. R. Heath-Brown. The Clarendon Press, Oxford University Press, New York, 1986.




\bibitem{Yangdaodao2022}
D. Yang, {\it Extreme values of derivatives of the Riemann zeta function}, Mathematika {\bf68} (2022), 486-510.


\bibitem{Yangdaodao2023}
D. Yang, {\it Omega theorems for logarithmic derivatives of zeta and $L$-functions}, arXiv: 2311.16371, 2023.

\bibitem{Yangdaodao2024}
D. Yang, {\it Extreme values of derivatives of zeta and $L$-functions}, Bull. Lond. Math. Soc. {\bf56} (2024), 79-95.


\bibitem{Yang2024}
Q. Yang, {\it Large values of $\zeta(s)$ for $1/2<\Re(s)<1$}, J. Number Theory {\bf254} (2024), 199-213.



\end{thebibliography}
\end{document}